\documentclass[11pt]{amsart}
\usepackage[letterpaper,textwidth=6.25in,textheight=8.95in,headsep=15pt]{geometry}
\usepackage{amsmath,amssymb,mathtools,booktabs,xcolor}
\usepackage[expansion=false]{microtype}
\definecolor{ink}{RGB}{21,68,103}
\usepackage[colorlinks,allcolors=ink,pdfauthor={Pakin Methawisal},
pdftitle={Linear-size coordinate subtensors for slice rank and partition rank}]{hyperref}
\newtheorem{theorem}{Theorem}[section]
\newtheorem{lemma}[theorem]{Lemma}
\newtheorem{corollary}[theorem]{Corollary}
\newtheorem{proposition}[theorem]{Proposition}
\theoremstyle{definition}
\newtheorem{example}[theorem]{Example}

\newcommand{\E}{\mathbb E}
\newcommand{\SR}{\operatorname{SR}}
\newcommand{\PR}{\operatorname{PR}}
\newcommand{\GR}{\operatorname{GR}}
\newcommand{\bPR}{\underline{\operatorname{PR}}}

\newcommand{\conv}{\operatorname{conv}}
\newcommand{\Span}{\operatorname{span}}
\newcommand{\calB}{\mathcal B}

\newcommand{\norm}[1]{\left\lVert#1\right\rVert}
\newcommand{\ip}[2]{\langle #1,#2\rangle}
\newcommand{\arxivref}[1]{\href{https://arxiv.org/abs/#1}{arXiv:#1}}
\newcommand{\boxT}{T|_{I_1\times\cdots\times I_d}}
\allowdisplaybreaks[1]
\title[Linear-size coordinate subtensors]{Linear-size coordinate subtensors\\for slice rank and partition rank}
\author{Pakin Methawisal}
\address{Mahidol University International College, Mahidol University, Thailand}
\begin{document}
\begin{abstract}
Let $d\ge3$. Over any field, every tensor of slice rank at least $\ell$ has a
subtensor on at most $\ell$ original coordinates per axis with slice rank
greater than $2\ell/(ed(\log d+3))$. For three axes the bound improves
to $\ell/11$. One ordering of each axis works for all
thresholds, simultaneously over all algebraic separable extensions of the
ground field, and over every extension when that field is perfect. The proof bounds the change in a minimum-norm support problem
when a coordinate is deleted and the bases are optimized again.
The deletion argument also gives a lower-tail bound for random restrictions at
density $\sigma$ on the scale of $\sigma^d$ times the original slice rank,
including uniform samples of fixed sizes.
For full partition rank we obtain linear sides and proportional retention
over perfect fields by a separate argument. It selects original homogeneous
equations of bounded degree while preserving a fraction of their common-zero
codimension, then uses the comparison between geometric and partition
rank over perfect fields.
\end{abstract}
\maketitle

\section{Which coordinates can be kept?}

A matrix of rank $r$ has an $r$-by-$r$ submatrix of rank $r$.
For three axes, Gowers's $11\times4\times15$ example has slice rank four
and every $4\times4\times4$ box has slice rank at most three
\cite[Proposition 2.1]{Karam}. We ask how much rank can always be kept
if we insist on the given coordinates.

For tensor statements we take $d\ge3$ and positive integer dimensions $n_i$
unless specified otherwise. Side lengths $b$ and rank thresholds $\ell$
are positive integers. Let $T\in V_1\otimes\cdots\otimes V_d$ with
$V_i=F^{n_i}$ over a field $F$.
A box $\boxT$ is obtained by projecting each $V_i$ onto the coordinates
in $I_i\subseteq[n_i]$. A slice is a product of a vector in one factor and
a tensor in the remaining factors. The \emph{slice rank} $\SR_F(T)$ is the
least number of slices summing to $T$. The \emph{partition rank} $\PR_F(T)$
allows any division of the axes into two nonempty groups in each product.
The two ranks agree for $d=3$. We suppress $F$ when the field is clear.

\begin{theorem}[Slice rank]\label{th:slice}
Let $d\ge3$, let $F$ be any field and let $r=\SR_F(T)>0$.
There are orderings of the original coordinates, one per axis, such that
for every integer $b\ge1$ the first $\min(b,n_i)$ coordinates $I_i$ satisfy
\begin{equation}\label{eq:main}
 \SR_F(\boxT)>\left(\frac{(d-1)^2}{r}+\frac{d^2}{b}\right)^{-1}.
\end{equation}
In particular, for $1\le\ell\le r$, sides of length $\ell$ suffice for
slice rank greater than $\ell/(d^2+(d-1)^2)$.
\end{theorem}

This first bound uses a quadratic objective. Theorem~\ref{th:power}
improves the fraction to $1/11$ for $d=3$ and gives a denominator of
order $d\log d$ in general.
The orders may depend on $T$ and $F$, but Corollary~\ref{cor:separable}
keeps the same bound over algebraic separable extensions, and over all
extensions of a perfect base, with $r$ measured over the original field.
The dependence on $\ell$ is optimal in order since a tensor with one side of length $b$
is a sum of at most $b$ slices. We do not know the best fraction.

\begin{theorem}[Full partition rank]\label{th:part}
For each $d\ge3$ there is $K_d$ depending only on $d$ such that, over
any perfect field $F$, if $\PR_F(T)\ge\ell\ge1$ then some box with
$|I_i|\le\ell$ has $\PR_F(\boxT)>\ell/K_d$. The same box satisfies this
lower bound after any extension of the field.
\end{theorem}

A field is perfect if all its algebraic extensions are separable.
This includes finite fields and fields of characteristic zero.
Theorem~\ref{th:part} uses a rank comparison as in
\cite[Corollary 7.4]{CY}. Section~\ref{sec:pr} gives the infinite-field
argument and identifies the finite-field inputs.
Theorem~\ref{th:slice} has no such dependency.
The distinction matters in four axes. For example,
$\sum_{i,j=1}^n e_i\otimes e_i\otimes e_j\otimes e_j$ has partition
rank one and slice rank $n$. Indeed, a sum of fewer than $n$ slices would
vanish after quotienting each factor by its listed singleton vectors.
Each of the two identity matrices would still have positive rank, since
the combined dimension lost from its two sides is less than $n$.
Their tensor product cannot vanish.

\subsection*{Comparison}
Karam's Conjecture 11.1 \cite{Karam} asks for a linear side bound and
a fixed positive rank fraction for each fixed family of partitions.
Theorems~\ref{th:slice} and~\ref{th:part} give two cases.
For target rank $s$ the following are sufficient bounds in order three.
\begin{center}
\small
\begin{tabular}{@{}llrr@{}}
\toprule
Result & Hypothesis & Initial rank & Side bound\\
\midrule
Karam \cite[Prop.\ 6.3]{Karam} & any field & $51s^3$ & $48s^3$\\
Draisma--Karam \cite[Sec.~4]{DK} & any field & $O(s^3)$ & $O(s^{3/2})$\\
Karam \cite[Cor.\ 2.8(i)]{Sparse} & antichain support & $3s$ & $s$\\
Theorem~\ref{th:power} & any field & $11s$ & $11s$\\
\bottomrule
\end{tabular}
\end{center}
An antichain has no two distinct positions comparable in the
coordinatewise order. The last row allows arbitrary support.
The question concerns a single tensor. It does not require one box for
every member of a linear family, exact preservation, or pairwise disjoint
coordinate sets.

\subsection*{Two proofs}
For slice rank, we put a probability distribution on the nonzero entries
in a basis. Its marginals measure how much probability each basis vector
carries. The difficulty is that after deleting an original coordinate,
a completely different basis may be optimal. Lemma~\ref{lem:deletion}
uses a basis adapted to two nested families of subspaces to control this
change. Section~\ref{sec:random} uses the same calculation for random boxes.

For partition rank, Section~\ref{sec:forms} chooses some of the original
equations cutting out a variety. An interpolation inequality controls
which components an equation misses. Degree controls how many components
a proper cut can create. Section~\ref{sec:pr} applies this argument once
per axis.

\section{A support calculation in arbitrary bases}\label{sec:support}

We give the proof with positive real numbers $\alpha_1,\ldots,\alpha_d$,
one per axis. Take all $\alpha_i=1$ for ordinary slice rank. Unequal
coefficients allow certain slice directions to be excluded later.

Fix a nonzero tensor $T$. A product basis $\calB$ consists of one basis of
each $V_i$ over $F$. Write $S_\calB$ for the tuples of basis vectors with
nonzero coefficient. Associate to $s\in S_\calB$ the real vector $v_s$ with
one $1$ in each block, at the position $s_i$, and all other entries zero.
On the direct sum of the real coordinate blocks put
\[
 \ip{x}{y}_\alpha=\sum_i\alpha_i\sum_j x_{ij}y_{ij},
 \qquad \norm{x}_\alpha^2=\ip{x}{x}_\alpha,\qquad A=\sum_i\alpha_i .
\]
Thus $\norm{v_s}_\alpha^2=A$. Define
\begin{equation}\label{eq:q}
 q_\calB=\min_{p\in\conv\{v_s:s\in S_\calB\}}\norm{p}_\alpha^2,\qquad
 q(T)=\max_\calB q_\calB,\qquad E(T)=1/q(T).
\end{equation}
Set $E(0)=0$ and leave $q(0)$ undefined. A point $p$ in the convex hull
is the vector of one-axis marginals of a distribution on the support.
Every block sums to one. All minima exist by compactness and the maximum
exists because there are only finitely many possible supports.
In particular $0<q(T)\le A$.

\begin{lemma}[Quadratic covers]\label{lem:cover}
$E(T)$ is the minimum of $\sum_{i,j}w_{ij}^2/\alpha_i$ over product
bases and nonnegative real weights such that
$\sum_i w_{i,s_i}\ge1$ for every tuple $s$ in the support.
For a maximizing basis in \eqref{eq:q} with nearest point $p$,
the minimizing weights are $w_{ij}=\alpha_i p_{ij}/q(T)$.
\end{lemma}
\begin{proof}
In a fixed basis let $p$ minimize the squared norm. The derivative at zero
along $(1-t)p+t v_s$ is nonnegative, so
\begin{equation}\label{eq:projection}
 \ip{p}{v_s}_\alpha\ge\norm{p}_\alpha^2=q_\calB .
\end{equation}
Equality holds on every tuple with positive mass in any distribution
realizing $p$, since the weighted average equals $q_\calB$.
Thus $\alpha_i p_{ij}/q_\calB$ are feasible and have cost $1/q_\calB$.
Conversely, averaging the cover inequalities and applying Cauchy--Schwarz gives
\[
 1\le\sum_{i,j}w_{ij}p_{ij}
 \le \left(\sum_{i,j}w_{ij}^2/\alpha_i\right)^{1/2}\sqrt{q_\calB}.
\]
Taking the minimum cost over bases proves the claim.
\end{proof}

\subsection*{Relation to earlier optimization problems}
Derksen's support program \cite[Corollary 4.2 and Theorem 4.4]{Derksen}
has the same covering inequalities and a linear objective.
For $\alpha_i=1$ the squared distance in \eqref{eq:q} is closely related
to the instability in \cite[Definition 4.4 and Lemma 4.5]{BGOWW}.
Indeed, put $u_{ij}=1/n_i$. Every $p-u$ has block sums zero, so
$\norm{p}^2=\sum_i 1/n_i+\norm{p-u}^2$. The distance to $u$ in a fixed
support polytope is the maximum of $\min_s\ip{a}{v_s}$ over block-sum-zero
vectors $a$ of norm at most one. The upper bound follows by averaging
against a nearest point and the reverse bound by taking the normalized
$p-u$ when it is nonzero, or $a=0$ otherwise. This is the positive part
of the centered support optimization. Our use of this quantity concerns
deletion of a specified coordinate and reoptimization in the quotient.

\begin{lemma}[Rounding]\label{lem:round}
For $\alpha_i=1$ and $d\ge3$,
\[
                 E(T)\le\SR_F(T)\le(d-1)^2 E(T).
\]
\end{lemma}
\begin{proof}
A slice decomposition supplies, in each factor, the span of the singleton
vectors used there. Choose bases extending bases of those spans.
Every support tuple meets at least one of the chosen spans, so the
corresponding zero-one weights give a cover of cost at most the number of
slices. Conversely, a set of basis vectors meeting every tuple gives a
slice decomposition by assigning each nonzero entry to one vector it meets.

For a minimizing fractional cover, choose $X$ uniformly in the simplex
$x_i\ge0$, $\sum_i x_i=1$. Set $\tau_i=(1-X_i)/(d-1)$.
Then $\sum_i\tau_i=1$. Select all vectors with $w_{ij}\ge\tau_i$.
Every support tuple is covered, since missing it would give a strict sum
less than one. For $0\le t\le1$, the simplex with $X_i\ge1-t$ is a copy
of the original scaled by $t$ in dimension $d-1$. Therefore
\[
 \Pr(\tau_i\le w)=\min\{1,((d-1)w)^{d-1}\}\le(d-1)^2w^2 .
\]
The expected number selected is at most $(d-1)^2 E(T)$. Some choice
attains at most this expectation.
\end{proof}

\section{Deleting an original coordinate}\label{sec:deletion}

A weighted basis on $V_i$ determines a \emph{flag}, the nested subspaces
$U_i(t)$ spanned by the vectors of level at least $t$. Here the level
will be $p_{ij}$. A nonzero vector $x$ has level
$\lambda_i(x)=\max\{t:x\in U_i(t)\}$, the smallest level among its
nonzero coordinates. A basis is adapted to a flag if it contains a basis
of every subspace in the flag. Assign its vectors their levels.
This preserves the multiset of levels because $\dim U_i(t)$ counts the
levels at least $t$.

\begin{lemma}[Change of adapted bases]\label{lem:flag}
Start with a basis maximizing \eqref{eq:q} and its minimizing $p$.
In any product basis adapted to its flags, the relabelled levels are again
the minimizing marginals and the squared distance is still $q(T)$.
\end{lemma}
\begin{proof}
Each old basis vector of level $t$ expands only in new vectors of level
at least $t$. A nonzero new coefficient has at least one nonzero
contribution from an old supported tuple. Hence every new support tuple
still satisfies
$\sum_i\alpha_i p_{i,s_i}\ge q(T)$ with the relabelled levels.
For the vector $p'$ of those levels and any new marginal vector $z$,
\[
 q(T)\le\ip{p'}{z}_\alpha
 \le\sqrt{q(T)}\,\norm{z}_\alpha.
\]
The new minimum squared norm is at least $q(T)$ and at most $q(T)$ by
maximality. Equality in Cauchy--Schwarz forces the minimizing $z$ to be
$p'$. This proves in particular that the relabelled vector is realized
by a distribution on the new support.
\end{proof}

Two flags on one finite-dimensional space admit a common adapted basis
over the given field. To see this, write them in increasing order as
$0=U_0\subset\cdots\subset U_a=V$ and $0=W_0\subset\cdots\subset W_b=V$.
In each $U_i\cap W_j$ choose a complement to
$(U_{i-1}\cap W_j)+(U_i\cap W_{j-1})$.
Induction on $i+j$ shows that the complements in the corresponding
rectangle span $U_i\cap W_j$. Their dimensions sum to $\dim(U_i\cap W_j)$
by telescoping, since the two summands intersect in $U_{i-1}\cap W_{j-1}$.
Combining bases of the complements proves the assertion.

\begin{lemma}[Loss under a line quotient]\label{lem:deletion}
Fix the maximizing flags above. Let $L=Fx$ be a line in one factor,
$t=\lambda_i(x)$ and $T'$ the image of $T$ under quotient by $L$ in
that factor. Put $q=q(T)$. If $t<1$, then $T'\ne0$ and
\begin{equation}\label{eq:step}
 q(T')\le q+(A-q)\left(\frac{t}{1-t}\right)^2 .
\end{equation}
For every $t$,
\begin{equation}\label{eq:loss}
 0\le E(T)-E(T')\le A\,t^2/q^2 .
\end{equation}
When all $\alpha_i=1$, the loss is also at most one.
\end{lemma}
\begin{proof}
First choose a product basis upstairs adapted to the flags and containing
$x$ in mode $i$. This is possible by extending the class of $x$ at its
level to a basis of that level modulo the higher levels, then completing
the flag. By Lemma~\ref{lem:flag} the mass on tuples using $x$ is $t$.
The other basis vectors project to a basis in the quotient. Their support
tuples survive with the same coefficients. Thus $t<1$ implies $T'\ne0$.

\smallskip
\noindent\emph{Compare the two optima.}
If $T'\ne0$, give it its own maximizing flags. On each unchanged factor
choose a basis adapted to both flags. On the quotient factor choose a
basis adapted both to the flags of $T'$ and to the projected flag
$\pi U_i(s)$, where $\pi:V_i\to V_i/L$. Lift each such basis vector at
its highest projected level and adjoin $x$. More precisely, lift
$\bar y$ to $y\in U_i(h(\bar y))$ with $h(\bar y)=\max\{s:\bar y\in\pi U_i(s)\}$.
For every $s$ we have
\[
 U_i(s)=\Span\{y:h(\bar y)\ge s\}\oplus (L\cap U_i(s)).
\]
Indeed the displayed lifts map bijectively to a basis of $\pi U_i(s)$,
and the kernel is $L$ for $s\le t$ and zero for $s>t$.
Thus the lifted basis with $x$ is adapted upstairs.
Lemma~\ref{lem:flag} now applies to both tensors. In these bases the
support downstairs is exactly the support upstairs with the tuples
using $x$ removed.

\smallskip
\noindent\emph{Remove probability mass.}
Realize the upstairs marginals $p$ by probabilities $\mu_s$ and write
$z=\sum_{s:\,s_i=x}\mu_s v_s$. Each block of $z$ is nonnegative and
sums to $t$, so $\norm{z}_\alpha^2\le At^2$. By the equality case
of \eqref{eq:projection}, $\ip{p}{z}_\alpha=tq$. For $t<1$,
$(p-z)/(1-t)$ is a feasible marginal vector downstairs, identifying
the deleted coordinate with zero. Consequently
\[
 q(T')\le\frac{\norm{p-z}_\alpha^2}{(1-t)^2}
 \le\frac{q-2tq+At^2}{(1-t)^2}
 =q+(A-q)\frac{t^2}{(1-t)^2}.
\]
The comparison uses a maximizing basis downstairs. Without that step
one would only have bounded the minimum in a single quotient basis.

In the adapted basis containing $x$, removing its weight from the
optimal cover leaves a cover downstairs. Thus $E(T')\le E(T)$,
also when $T'=0$. For the other
direction put $b_0=\norm{p-z}_\alpha^2$. For $t<1$, $b_0>0$, and
\[
 E(T')\ge \frac{(1-t)^2}{b_0}
 \ge \frac{2(1-t)}{q}-\frac{b_0}{q^2}
 =\frac1q-\frac{\norm{z}_\alpha^2}{q^2}.
\]
The second inequality is the square $((1-t)q-b_0)^2\ge0$.
For $t=1$, $E(T)\le A/q^2$ since $q\le A$.
Finally, for unit $\alpha_i$ lift a minimizing cover of $T'$ to any
lift of its bases and put weight one on $x$. This covers every removed
tuple at extra cost one, also when $T'=0$.
\end{proof}

\begin{example}[Why a basis change matters]
Let $T=(e_1+e_2)\otimes f\otimes g$ with nonzero $f,g$ and unit
$\alpha_i$. In bases containing $e_1+e_2,f,g$, respectively, the support is a single tuple
and $q=3$. The level-one space in the first factor is $F(e_1+e_2)$.
Both original coordinate lines have level zero. Deleting either one
leaves a nonzero pure tensor with $q=3$. Keeping $f,g$ in the other bases and reverting to $e_1,e_2$, both entries
can carry positive probability. Those probabilities alone would miss
the zero loss.
\end{example}

\subsection*{One ordering for all side lengths}
For any basis $e_1,\ldots,e_n$ in the factor being shortened, at most
$\dim U_i(s)$ of its vectors can lie in $U_i(s)$. Thus the sorted
levels of these vectors are termwise bounded by the sorted marginals in
an adapted basis. In particular
\begin{equation}\label{eq:levels}
 \sum_j\lambda_i(e_j)\le1,\qquad
 \sum_j\lambda_i(e_j)^2\le\sum_j p_{ij}^2 .
\end{equation}
For $n>1$ delete an original coordinate of level $t\le1/n$.
It exists by \eqref{eq:levels}. The quotient is precisely the operation
of omitting that coordinate. Writing $q'$ for the new value,
\eqref{eq:step} gives
\[
 A-q'\ \ge\ (A-q)\left(1-\frac{1}{(n-1)^2}\right).
\]
Recompute the flags after each deletion. If the side shrinks from $N$
to $b<N$, interspersed with deletions elsewhere, its factors multiply to
\[
 \prod_{n=b+1}^N\frac{n(n-2)}{(n-1)^2}
 =\frac{N(b-1)}{b(N-1)}\ge 1-\frac1b .
\]
For $N\le b$ the product is one. Delete from a longest axis until every
side is one. Order each axis in reverse deletion order, with its survivor
first. At the first stage with all sides at most $b$ the remaining lengths
are exactly $\min(n_i,b)$. Writing $T_b$ for this box, we have
\begin{equation}\label{eq:tele}
 q(T_b)\le A-(A-q(T))(1-1/b)^d < q(T)+Ad/b .
\end{equation}
Indeed $1-(1-1/b)^d\le d/b$ and $q(T)>0$.
With $A=d$, Lemma~\ref{lem:round} yields
$1/\SR(T_b)\le q(T_b)<(d-1)^2/r+d^2/b$.
This proves Theorem~\ref{th:slice}.

\begin{corollary}[Prescribed directions]\label{cor:directions}
Fix a nonempty subset $J$ of the axes. Theorem~\ref{th:slice} also holds
when every slice must have its singleton direction in $J$. Both $r$ and
the rank of the retained box are measured using only directions in $J$. For $1\le\ell\le r$ the side
lengths are $\min(\ell,n_i)$, since $r$ can exceed $n_i$ for $i\notin J$.
\end{corollary}
\begin{proof}
Set $\alpha_i=1$ on $J$ and $0<\alpha_i=\eta<1/((d-1)^2r)$ elsewhere.
The allowed slice decompositions give $E(T)\le r$, and the same upper
comparison holds on every box with its own allowed rank.
In the rounding argument charge each selected vector $1/\alpha_i$.
Some cover has total charge at most $(d-1)^2 E(T)\le(d-1)^2r$.
A single disallowed vector would exceed this charge. Thus the cover
uses only allowed directions and $r\le(d-1)^2E(T)$. Apply
\eqref{eq:tele} with $A\le d$.
\end{proof}

This also handles any family of bipartitions for which one can choose
one side of each split so that the chosen sides are pairwise disjoint.
Group each chosen side into one axis and each remaining index separately.
The rank in question is exactly the prescribed-direction rank of the
grouped tensor. Keeping $b$ tuples of a group uses at most $b$ coordinates
in each constituent axis. Taking the product of those sets only enlarges
the restriction, so its rank is at least the grouped rank. The sets
remain nested. Ordering each original axis by the first budget at which
a coordinate appears, with unused coordinates last, puts each retained set
inside the corresponding prefix. If there are just two groups, a matrix minor suffices
and nested minors follow by pivoting. This argument does not handle
crossing cuts such as $12|34$ and $13|24$ together.

\subsection{Canonical flags and separable extensions}\label{sec:separable}

The common-adapted-basis and strict-convexity descent mechanism also appears
in Barez \cite[Sections 3--5 and 9]{Barez} for entropy-type support
functionals. We apply Lemma~\ref{lem:flag} to the quadratic objective here.
No equality of ordinary slice ranks under extension is asserted.

\begin{proposition}\label{prop:descent}
Fix positive real axis weights $\alpha_i$ and $T\ne0$ over $F$.
The weighted flags of maximizing bases in \eqref{eq:q} are unique and are
preserved by every tuple of invertible maps on the respective factors
whose tensor product sends $T$ to a nonzero multiple of itself.
For every algebraic separable extension $L/F$,
\[
                    q_L(T_L)=q_F(T),\qquad E_L(T_L)=E_F(T).
\]
If $F$ is perfect, the equalities hold for every field extension $L/F$.
\end{proposition}
\begin{proof}
Given two maximizing flag systems, choose a common adapted basis on each
axis. Lemma~\ref{lem:flag} makes both relabelled level arrays minimizing
marginals in that same basis. Strict convexity makes the arrays equal.
A basis and its level array determine the weighted flag, proving uniqueness.
A projective stabilizer sends a maximizing basis to another with the same
support and levels, so preserves the flags.

First suppose $L/F$ is finite Galois. Each Galois conjugate of a maximizing
basis has the same support and is maximizing. Uniqueness makes every flag
step Galois invariant. The unique reduced row-echelon matrix representing
a step is then fixed entrywise, so has entries in $F$. Choose $F$-bases
adapted to all descended steps. After extension they remain adapted, and
Lemma~\ref{lem:flag} makes them maximizing over $L$. Their support is
unchanged by extension. This proves equality, including for arbitrary
positive real $\alpha_i$.

A finite separable extension is contained in a finite Galois normal
closure; monotonicity of the maximum over bases gives the equality by a
sandwich. For arbitrary algebraic separable $L/F$, the finitely many
entries of a maximizing basis lie in a finite separable subextension.
The maximum is attained by the finite-support observation following
\eqref{eq:q}. Apply the finite case.

Finally, any support pattern realized in a product basis over an arbitrary
extension is realizable over $\overline F$. Encode its basis matrices and
supported coefficients as variables, equate their tensor expansion to $T$,
and impose nonvanishing by one inverse variable for the product of basis
determinants and specified nonzero coefficients. An extension-field point
makes this polynomial ideal proper. Faithful extension and the weak
Nullstellensatz give a point over $\overline F$ with the same support.
Thus $q_L\le q_{\overline F}$. If $F$ is perfect, separable descent gives
$q_{\overline F}=q_F$, and the reverse inequality is monotonicity.
Reciprocals give the assertions for $E$.
\end{proof}

\begin{corollary}[Nested orders after scalar extension]\label{cor:separable}
The orderings constructed over $F$ in the proof of
Theorem~\ref{th:slice} by the deletions leading to \eqref{eq:tele},
with $r=\SR_F(T)$, satisfy
\[
 \SR_L((T_b)_L)>
 \left(\frac{(d-1)^2}{r}+\frac{d^2}{b}\right)^{-1}
\]
simultaneously for every integer $b\ge1$ and every algebraic separable
extension $L/F$. If $F$ is perfect, every field extension $L/F$ is allowed.
\end{corollary}
\begin{proof}
Keep the orders used in \eqref{eq:tele}. Proposition~\ref{prop:descent}
applies to every resulting box. Then
\[ E_L((T_b)_L)\le\SR_L((T_b)_L). \]
Use $q_F(T)\le(d-1)^2/r$ from Lemma~\ref{lem:round}.
\end{proof}

\begin{example}[A quadratic inseparable example]
Let $F$ be imperfect of characteristic $p$, choose $a\notin F^p$, and
put $K=F[t]/(t^p-a)$. Let $\ell:K\to F$ extract the coefficient of
$t^{p-1}$ and regard $T(x,y,z)=\ell(xyz)$ as a tensor on three copies of
$K^\vee=\operatorname{Hom}_F(K,F)$. This construction is from
Barez \cite[Section 9.3, Proposition 9.1]{Barez}; our calculation concerns
$q$ at unit axis weights, rather than the functionals calculated there.
Then
\[
 q_F(T)=\frac3p,\qquad
 q_K(T_K)=\frac{2(2p+1)}{p(p+1)},\qquad
 \frac{q_K(T_K)}{q_F(T)}=\frac{2(2p+1)}{3(p+1)}>1.
\]
The ratio tends to $4/3$ as $p$ grows.
\end{example}
\begin{proof}
Fixing any nonzero first input over $F$ gives a nonsingular bilinear
pairing: multiplication by that input is invertible, and $\ell\ne0$.
In any bases, each of the $p$ first-mode slices therefore has a supported
permutation in its determinant expansion. Put mass $1/p^2$ on the $p$
chosen entries in each slice. All three marginals are uniform. Their
squared norm $3/p$ is the smallest possible, so every basis gives this
value and $q_F(T)=3/p$.

As a $K$-algebra, $K\otimes_F K=K[\epsilon]/(\epsilon^p)$ with
$\epsilon=1\otimes t-t\otimes1$. The extended functional extracts the
coefficient of $\epsilon^{p-1}$: expansion in the power basis is triangular
and monic. Thus in dual monomial bases the support of $T_K$ is exactly
$i+j+k=p-1$, with $0\le i,j,k<p$.
The field $K$ is infinite. Choose $\lambda\in K^*$ with
$1,\lambda,\ldots,\lambda^{p-1}$ distinct. Scaling the $j$th dual vector
on each axis by $\lambda^j$ fixes $T_K$ projectively. By
Proposition~\ref{prop:descent}, each optimal flag step is invariant under
this diagonal map. Lagrange polynomial projections onto its distinct
eigenvalues show that every step is a span of monomial vectors. Those
bases are therefore adapted to an optimizer, so Lemma~\ref{lem:flag}
shows that their value equals $q_K(T_K)$.

Uniform probability on the $p(p+1)/2$ support tuples gives the marginal
$u_j=2(p-j)/(p(p+1))$ on each leg. Every support tuple has
$u_i+u_j+u_k=2(2p+1)/(p(p+1))=\norm{u}^2$, where $u$ denotes all
three marginal blocks. Hence every feasible $z$ satisfies
$\ip{u}{z}=\norm{u}^2$ and
$\norm{z}^2=\norm{u}^2+\norm{z-u}^2$. This proves the second value.
\end{proof}

\subsection{Higher powers and dependence on the order}\label{sec:power}

The quadratic calculation gave an explicit telescoping product.
Other powers reduce the loss as $d$ grows. We use unit axis weights here.

\begin{theorem}\label{th:power}
Let $d\ge3$, let $F$ be any field and let $r=\SR_F(T)>0$. Fix a real $a\ge1$ and put $s=1+1/a$.
There are orderings of the original coordinates for which the prefix
boxes $T_b$ of side lengths $\min(b,n_i)$ satisfy, simultaneously for all
integers $b\ge1$,
\begin{equation}\label{eq:strong}
 \SR_F(T_b)>
 \left(\frac{(d-1)^s}{r}+\frac{(a+1)d^s}{2b}\right)^{-1}.
\end{equation}
The same orders retain this bound over the extensions in
Corollary~\ref{cor:separable}. The orders may depend on $a$.
For $b\le r$, taking $a=\log d$ gives
$\SR_F(T_b)>2b/(ed(\log d+3))$. For $d=3$ and $b\le r$, $a=2$ gives
$\SR_F(T_b)>b/(2\sqrt2+9\sqrt3/2)>b/11$.
\end{theorem}
\begin{proof}
Put $k=a+1$. In each basis minimize $\sum_j p_j^k$ on the same marginal
polytope, with $j$ now ranging over all coordinates in all blocks. Maximize
the resulting minimum over bases, writing its value as $Q=R^a$.
Set $E_a=1/R$ and $E_a(0)=0$. The derivative argument gives
$\sum_j p_j^a(v_u)_j\ge Q$ on each supported tuple $u$ in a maximizing
basis, with equality on tuples of positive mass. Thus $w_j=p_j^a/Q$
is a cover of cost $\sum_j w_j^s=Q^{1-s}=1/R$.
For any cover in any basis, averaging against the minimizing marginal
$p_0$ in that basis gives
\[
 1\le\sum_j w_j(p_0)_j\le
  \left(\sum_jw_j^s\right)^{1/s}\left(\sum_j(p_0)_j^k\right)^{1/k}
 \le\left(\sum_jw_j^s\right)^{1/s}Q^{1/k}.
\]
Hence $E_a$ is the minimum cost over bases. Since $s\le2\le d-1$,
the same thresholds as in Lemma~\ref{lem:round} give
\begin{equation}\label{eq:powerround}
                 E_a\le\SR_F\le (d-1)^s E_a .
\end{equation}

For any basis adapted to the levels of $p$, the relabelled vector
still satisfies the supporting inequalities, since $x\mapsto x^a$
is increasing. For a minimizing marginal $y$ in this basis,
\[
 Q\le \sum_j p_j^a y_j
 \le Q^{a/k}\Big(\sum_j y_j^k\Big)^{1/k}\le Q .
\]
Equality in H\"older and the unit block sums give $y=p$.
Thus the construction of simultaneous adapted bases in
Lemma~\ref{lem:deletion} applies to this objective. Strict convexity
again gives unique flags by comparing two optimizers in a common
adapted basis. The descent proof of Proposition~\ref{prop:descent}
therefore preserves $Q$ and $R$ over the same extensions.

Delete a line of level $t<1$ and write $z$ for the deleted marginals
in simultaneous adapted bases. As before,
$0\le z_j\le p_j$, $\sum_j p_j^a z_j=Qt$, and
$\sum_j z_j^k\le dt^k$. Write $R'$ for the optimum after deletion.
We need two estimates for $B=\sum_j(p_j-z_j)^k$, since
$(R')^a\le B/(1-t)^k$.
First, $(p_j-z_j)^k\le p_j^a(p_j-z_j)$ gives
\begin{equation}\label{eq:linear}
                       B\le Q(1-t).
\end{equation}
Second, Taylor's formula bounds the second derivative along the
segment by $ka p_j^{a-1}$, omitting zero coordinates. Thus
\[
 B\le Q(1-kt)+\tfrac{ka}2\sum_j p_j^{a-1}z_j^2.
\]
For $a>1$ use H\"older on
$(p_j^a z_j)^{(a-1)/a}(z_j^{a+1})^{1/a}$. This gives
\[
 \sum_j p_j^{a-1}z_j^2
 \le(Qt)^{(a-1)/a}(dt^k)^{1/a}
 =R^{a-1}d^{1/a}t^2.
\]
For $a=1$ use $\sum z_j^2\le dt^2$ directly.
Put $H=k d^{1/a}t/(2R)$. Then $B/Q\le1-t+a t(H-1)$.
If $H\le1$, then
\[
 1-t+a t(H-1)\le (1-t)(1+a t(H-1))
 \le(1-t)(1+t(H-1))^a .
\]
The first inequality has slack $a t^2(1-H)\ge0$. The second is Bernoulli's
inequality with $1+t(H-1)\ge1-t>0$. If $H\ge1$, \eqref{eq:linear} gives
$B/Q\le1-t\le(1-t)(1+t(H-1))^a$.
In either case $(R'/R)^a\le ((1-t+tH)/(1-t))^a$, which yields
\begin{equation}\label{eq:powerstep}
                R'\le R+\frac{a+1}2 d^{1/a}\frac{t^2}{1-t}.
\end{equation}
At side length $n>1$ a coordinate has $t\le1/n$, by
\eqref{eq:levels}. It costs at most $(a+1)d^{1/a}/(2n(n-1))$.
Shorten a longest side as before. The sum of $1/(n(n-1))$ down to
length $b$ from $N>b$ is $1/b-1/N<1/b$. There are $d$ axes, and
$R(T)\le(d-1)^s/r$ by \eqref{eq:powerround}. Inverting proves
\eqref{eq:strong}. Descent preserves $R$ on each chosen box.
For $a=\log d$, $d^s=ed$ and $(d-1)^s<ed$. For $d=3,a=2$ the
two denominator coefficients sum to $2\sqrt2+9\sqrt3/2<11$.
\end{proof}

\section{Random restrictions}\label{sec:random}

Use unit $\alpha_i$ throughout this section. Choose each coordinate on
each axis independently with probability $\sigma$. Let $T_\sigma$ be
the resulting tensor, zero when a side is empty. Bri\"et and Castro-Silva
\cite[Theorem 1.4 and its proof]{BCS} obtain a threshold
$(\sigma/4)^d\operatorname{rk}(T)$ with an exponential tail for a broad
class of ranks. We give a direct bound for slice rank with no
density-dependent prefactor.

\begin{theorem}\label{th:random}
For $0<\sigma\le1$ and $0\le z<1$,
\begin{equation}\label{eq:laplace}
 \E(1-z)^{E(T_\sigma)}\le(1-\sigma^d z)^{E(T)} .
\end{equation}
In particular, if $d\ge3$, $r=\SR_F(T)$ and $0<\varepsilon<1$, then
\[
 \Pr\!\left\{\SR_F(T_\sigma)\le
 (1-\varepsilon)\frac{\sigma^d r}{(d-1)^2}\right\}
 \le \exp\!\left(-\frac{\varepsilon^2\sigma^d r}{2(d-1)^2}\right).
\]
\end{theorem}

\begin{proof}
Regard the coordinate sets as disjoint by tagging each with its axis.
For a subset $S$ of their union, let $Y(S)$ be $E$ of the induced box.
Write $\delta_x=Y(S)-Y(S\setminus\{x\})$ for $x\in S$.
We claim
\begin{equation}\label{eq:self}
 0\le\delta_x\le1,\qquad\sum_{x\in S}\delta_x\le dY(S).
\end{equation}
The zero case is immediate. Otherwise use one maximizing flag system
for the box on $S$. For each deletion Lemma~\ref{lem:deletion} allows
a different quotient basis. The levels in \eqref{eq:levels} all come
from the same upstairs flags. Hence
$\sum_x\delta_x\le d\sum_{i,j}p_{ij}^2/q^2=d/q=dY(S)$.
This is the self-bounding condition of \cite{BLM} with parameters $(d,0)$.

Let $S$ now be sampled with parameter $p$ and put
$H(p,z)=\E_p(1-z)^{Y(S)}$.
Differentiating in each inclusion probability separately and then
setting them all to $p$ gives
\[
 pH_p=\E_p\left[(1-z)^{Y(S)}
       \sum_{x\in S}\bigl(1-(1-z)^{-\delta_x}\bigr)\right].
\]
Indeed, the derivative for
one coordinate is the value with it present minus the value with it
absent, averaged over the other coordinates. Multiplication by $p$
restricts this difference to outcomes containing that coordinate.
By convexity on $[0,1]$,
$(1-z)^{-\delta}-1\le\delta z/(1-z)$.
Using \eqref{eq:self} gives
\[
 pH_p\ge -\frac{dz}{1-z}\E_p\big[Y(S)(1-z)^{Y(S)}\big]=dzH_z .
\]
Along $z(p)=z(\sigma/p)^d$ the derivative of $H(p,z(p))$ is
$H_p-dz(p)H_z/p\ge0$. Compare $p=\sigma$ with $p=1$ to obtain
\eqref{eq:laplace}.

Put $m=\sigma^d r/(d-1)^2$. On the event in the theorem,
$E(T_\sigma)\le(1-\varepsilon)m$ by Lemma~\ref{lem:round}.
With $z=\varepsilon$, Markov's inequality and
$\sigma^d E(T)\ge m$ bound its probability by
\[
 (1-\varepsilon)^{-(1-\varepsilon)m}e^{-\varepsilon m}
 \le e^{-\varepsilon^2m/2}.
\]
For the last step integrate $-\log(1-u)\ge u$ from $0$ to $\varepsilon$.
\end{proof}

For a diagonal tensor of length $r$ the surviving rank has distribution
$\operatorname{Bin}(r,\sigma^d)$. In fact reversing one axis makes the
support an antichain, so the Sawin--Tao formula
\cite[Proposition 1.3]{Sparse} gives the number of surviving diagonal
entries. Each survives independently with probability $\sigma^d$.
In particular for $\sigma^d\le1/2$ the probability of rank zero is
$(1-\sigma^d)^r\ge e^{-2\sigma^d r}$. This accounts for the scale
in the exponential bound.

\subsection*{Independent axes and fixed sizes}

Write $J(T)$ for the minimum \emph{linear} cost of a support cover over
all bases. In the perfect-field setting see \cite[Section 4]{Derksen}.
We work with the basis definition over every field.
The cost $E_a$ tends to $J$ as $a\to\infty$, since weights can be clipped
at one and $w^{1+1/a}\to w$ uniformly on $[0,1]$.
For every axis $i$,
\begin{equation}\label{eq:axis}
 0\le J(T)-J(T\setminus x)\le1,\qquad
 \sum_{x\text{ on axis }i}\big(J(T)-J(T\setminus x)\big)\le J(T).
\end{equation}
Here $T\setminus x$ deletes one coordinate. In a minimizing basis
write the coordinate vector $x$ as a linear combination and remove a
basis vector of least weight among those with nonzero coefficient.
The others project to a basis, and the omitted vector projects to a
combination of vectors of at least its weight. Thus the remaining weights
cover the image. Conversely, lifting a quotient cover and assigning
weight one to $x$ gives the upper bound on the loss. For the sum use \eqref{eq:linear}, which
implies $R'\le R/(1-t)$ and hence $E_a(T\setminus x)\ge(1-t)E_a(T)$.
This also holds at $t=1$. Sum the levels on one axis by
\eqref{eq:levels} before passing to the limit.

We use the classical $d/2$ rounding for $d$-partite covers,
as in \cite[Section 4]{Derksen}. To see it directly, couple $d$
uniform $[0,1]$ variables with sum $d/2$. Use pairs $U,1-U$.
For odd $d$ also use a randomly permuted triple $V,V+1/2,1-2V$
with $V$ uniform on $[0,1/2]$. Each marginal of that permutation
is uniform and the sum is $3/2$. Multiply all variables by $2/d$
to get thresholds summing to one. Each vector of weight $w$ is
chosen with probability at most $dw/2$. Thus
$J(T)\le\SR_F(T)\le dJ(T)/2$.

\begin{theorem}\label{th:fixed}
Let $d\ge3$. Independently on each axis $i$, either keep coordinates independently
with probability $\sigma_i$ or choose a uniform subset of size $m_i$
and put $\sigma_i=m_i/n_i$. The two rules may be mixed across axes.
Write $r=\SR_F(T)$, $\rho=\prod_i\sigma_i$, and $U$ for the resulting box.
For $0\le z<1$ and $0<\varepsilon<1$,
\[
 \E(1-z)^{J(U)}\le (1-\rho z)^{J(T)},\qquad
 \Pr\!\left\{\SR_F(U)\le (1-\varepsilon)\frac{2\rho r}{d}\right\}
 \le \exp(-\varepsilon^2\rho r/d).
\]
\end{theorem}
\begin{proof}
For independent sampling of one axis, fix all other axes.
Equation~\eqref{eq:axis} gives $pH_p\ge zH_z$ in the proof of
Theorem~\ref{th:random}, using $Y=J$ and differentiating on that axis
alone. This replaces $z$ by $\sigma_i z$. Zero density is immediate.

For a uniform deletion on an axis of current size $n$ write $y$ for
the current $J$ and $\delta$ for its decrease. Conditional on the
current tensor, $\E\delta\le y/n$ and $0\le\delta\le1$.
If $y=0$ there is no loss. Otherwise $y\ge1$ since a supported
tuple requires weight at least one. By convexity in $\delta$, followed
by Bernoulli's inequality,
\[
 \E(1-z)^{y-\delta}
 \le(1-z)^y\left(1+\frac{yz}{n(1-z)}\right)
 \le\big(1-(1-1/n)z\big)^y .
\]
Successive uniform deletions give a uniform subset. Applying the bounds
backwards multiplies $z$ by $\prod_{n=m_i+1}^{n_i}(1-1/n)=m_i/n_i$.
Iterate over axes and apply the preceding Markov argument with
$m=2\rho r/d\le\rho J(T)$.
\end{proof}

\section{Selecting original equations}\label{sec:forms}

We turn to partition rank. Its allowed factors may occupy overlapping
groups of axes. Instead of putting weights on basis vectors, we put
weights on the irreducible components of a common zero set.

Let $m,n\ge1$ and $D\ge2$ be integers. Let $f_1,\ldots,f_m$ be homogeneous
polynomials of positive degrees at most $D$ on $\overline F^n$, allowing
zero polynomials.
Write $Z(S)$ for the common zeros of the equations indexed by $S$,
$h(S)=n-\dim Z(S)$ and $g=h([m])$. Thus $h(\varnothing)=0$.

\begin{theorem}[Selection with a budget]\label{th:selection}
If $g>0$ and $B\ge1$ is an integer, there is $I\subseteq[m]$ with
\[
 |I|\le B,\qquad h(I)>\frac{gB}{D(g+B)} .
\]
\end{theorem}

The indices must come from the original list. For $xy,xz,yz$ in three
variables, every pair shares a factor, so its common zeros have
codimension one. The full zero set is the union of the coordinate axes,
of codimension two. Thus every ordering stalls at the second choice.

\begin{lemma}[Interpolation]\label{lem:interp}
Let $R_1,\ldots,R_J\subseteq[m]$ be a list, allowing repetitions.
Suppose each index occurs at least $N\ge1$ times. Then
\[
 \sum_{s=1}^J h(R_s)\ge\lceil N/D\rceil g .
\]
Consequently, for sets $S_v$ and nonnegative rational weights $a_v$,
\begin{equation}\label{eq:weighted}
 \min_j\sum_{v:\,j\in S_v}a_v\le\frac Dg\sum_v a_v h(S_v)
 \qquad(g>0).
\end{equation}
\end{lemma}
\begin{proof}
Put $L=\lceil N/D\rceil$ and choose $J$ distinct scalars $t_s$ in the
algebraic closure. Evaluation at these points embeds the $Ln$-dimensional
space of vector polynomials $p(t)$ of degree at most $L-1$ into
$(\overline F^n)^J$. Indeed the first $L$ evaluations are already
a linear isomorphism onto $(\overline F^n)^L$.

Let $W$ be the paths with $p(t_s)\in Z(R_s)$ for all $s$.
Each irreducible component $V$ of a homogeneous zero locus contains zero.
The closure of the image of $\overline F\times V$ under scalar multiplication
is irreducible, lies in that locus and contains $V$, so equals $V$.
Take a largest component for each $s$. Their product meets the evaluation
subspace at zero. The affine dimension theorem \cite[Ch.~I, Sec.~7]{Hart}
gives
\[
 \dim W\ge\sum_s(n-h(R_s))-(J-L)n=Ln-\sum_s h(R_s).
\]
For a path in $W$, each $f_j(p(t))$ has at least $N$ roots and degree
at most $D(L-1)<N$. It vanishes identically. The first $L$ evaluations
therefore lie in $Z([m])^L$, so $\dim W\le L(n-g)$.
This proves the first inequality.

Clear denominators with an integer $H>0$ and repeat $S_v$ exactly
$Ha_v$ times. If the minimum coverage $N=H\min_j\sum_{v:j\in S_v}a_v$
is zero, \eqref{eq:weighted} is immediate. Otherwise
$H\sum_v a_vh(S_v)\ge Ng/D$, which gives the claim.
\end{proof}

\begin{proof}[Proof of Theorem~\ref{th:selection}]
Set $K=\lfloor gB/[D(g+B)]\rfloor$. If $K=0$, one nonzero form
suffices. Assume $K\ge1$. We will eliminate all components of codimension
at most $K$. Give a component $V$ of codimension $e\le K$ mass
\[
 a_V=\deg(V)w_e,\qquad
 w_e=\frac{g^{K-e}}{(K-e)!},\qquad w_{K+1}=0,\qquad
 \frac{w_{e+1}}{w_e}=\frac{K-e}{g}.
\]
The degree is that of the projective closure. Let $\Phi_t$ be the total
tracked mass after $t$ choices. Each mass is at least one since $K<g$,
and $\Phi_0=g^K/K!$.

For each tracked $V$, the set $S_V$ of original forms vanishing identically
on $V$ has $h(S_V)\le e(V)$. By \eqref{eq:weighted} some index $j$ leaves
intact components of total mass at most $\sum_V a_V De(V)/g$.
This is less than $\Phi_t$ if $\Phi_t>0$, since $DK/g<1$.
An already chosen index would leave every component intact, so $j$ is new.

A proper section of $V$ by $f_j$ contains zero and has pure codimension
$e+1$ in the ambient space by the principal ideal theorem. B\'ezout's
inequality bounds the sum of the degrees of its distinct components by
$D\deg(V)$ \cite[Ch.~I, Sec.~7]{Hart}. Indeed one can intersect the
projective closure with the distinct irreducible factors of $f_j$,
discard components at infinity and ignore multiplicities.
Each new component comes from
a section of an old component, by irreducibility and maximality in the
finite union of sections. Untracked parents cannot have tracked children.
Counting shared children repeatedly and allowing the cut bound for every
tracked parent therefore gives
\[
 \Phi_{t+1}\le\sum_V a_V\left(\frac{De(V)}g+
                       D\frac{w_{e(V)+1}}{w_{e(V)}}\right)
             =\frac{DK}{g}\Phi_t .
\]
The factorial in $w_e$ makes this last factor independent of $e$.

Put $\rho=DK/g\in(0,1)$. Stop as soon as no tracked component remains.
If all indices are exhausted this has already happened, since $g>K$.
Otherwise after $B$ steps, using $K^K/K!\le e^K$,
\[
 \Phi_B\le\rho^B\frac{g^K}{K!}
       =\rho^{B-K}\frac{(DK)^K}{K!}\le\rho^{B-K}(De)^K .
\]
We have $\rho+DK/B\le1$, hence $B/K\ge D/(1-\rho)$.
Integrating $1/t$ on $[\rho,1]$ and using convexity at the midpoint gives
$\log(1/\rho)\ge2(1-\rho)/(1+\rho)$. Thus
\[
 (B/K-1)\log(1/\rho)\ge\frac{2(D-1+\rho)}{1+\rho}\ge D,
\]
where the last inequality is $(D-2)(1-\rho)\ge0$.
It follows that $\Phi_B\le(De^{1-D})^K<1$, since $\log D<D-1$.
Every surviving tracked component would contribute at least one.
We conclude that $h(I)\ge K+1$.
\end{proof}

For comparison, exact codimension $g>0$ for quadrics may require
$\binom{g+1}{2}$ original equations, the projective Helly bound of
Deza and Frankl \cite[Corollary 2]{DF} on a general $g$-dimensional
linear section. Indeed a general such section meets the full cone only at
zero since its projectivization has dimension $g-1$ and the projectivized
cone has dimension at most $n-g-1$. Choose original restrictions spanning the
restricted quadrics on that section. Any component of smaller
codimension would meet the section in positive dimension. Conversely,
take every $x_ix_j$ with $1\le i<j\le g+1$. The full zero set is the
union of the coordinate axes. Omitting any one equation leaves a coordinate
plane. This obstruction concerns the equation list alone.

\section{Full partition rank and geometric rank}\label{sec:pr}

View $T$ as a multilinear polynomial. Its geometric rank $\GR(T)$ is
the codimension over $\overline F$ of
\[
 \{(x_1,\ldots,x_{d-1}):T(x_1,\ldots,x_{d-1},\,\cdot\,)=0\}.
\]
We recall two facts of Kopparty, Moshkovitz and Zuiddam
\cite[Sec.~1.5 and Theorem 5]{KMZ}. First, the choice of the last axis does
not matter. Fix the remaining $d-2$ inputs and stratify them by the rank $s$
of the matrix in the two axes being compared. Above the rank-$s$ stratum
the kernel in either direction has dimension equal to its input dimension
minus $s$. On a chart with a fixed invertible $s$-minor, solving for the
pivot variables gives a product with a space of that dimension. The total
codimension is therefore the minimum of the stratum codimension plus $s$,
the same in either direction. Second, $\GR(T)\le\PR_F(T)$. From each
product term choose the factor omitting the last variable. The common zeros
of these factors contain zero, have codimension at most the number of
terms and lie in the displayed locus.

\begin{proposition}[Unequal budgets]\label{prop:budgets}
Suppose $d\ge3$, $D=d-1$, $g_0=\GR(T)>0$ and $B_1,\ldots,B_d$ are
positive integers in the order of the axes to be shortened.
Over every field there is a box $U$ using at most $B_i$ labels on axis $i$
such that
\begin{equation}\label{eq:budgets}
 \frac1{\GR(U)}<\frac{D^d}{g_0}+
                     \sum_{i=1}^{d}\frac{D^{d-i+1}}{B_i}.
\end{equation}
In particular the budgets can be assigned to the axes in decreasing
order to minimize the displayed upper bound.
\end{proposition}
\begin{proof}
At step $i$ the coefficients of the $i$th input are original
coordinate contractions, each a form of degree $D$ in the remaining inputs.
Their common zeros have codimension $g_{i-1}$ by symmetry.
Theorem~\ref{th:selection} retains at most $B_i$ of these forms, and
the new tensor has geometric rank
\[
 g_i>\frac{g_{i-1}B_i}{D(g_{i-1}+B_i)},\qquad
 \frac1{g_i}<\frac D{g_{i-1}}+\frac D{B_i}.
\]
The choice over $\overline F$ keeps indices of the given array.
Iterating gives \eqref{eq:budgets}. The first step has the largest
coefficient on its reciprocal budget. For $a\ge b$ and $X\ge Y>0$,
$a/Y+b/X-(a/X+b/Y)=(a-b)(1/Y-1/X)\ge0$.
Exchanging inverted pairs proves the order assertion.
\end{proof}

\subsection*{The comparison over perfect fields}

We give a choice of constants for the comparison in
\cite[Corollary 7.4]{CY}. Over infinite fields we give the
direct-sum argument of \cite[Proposition 4.8 and Theorem 4.9]{CYinf}
with the interpolation step of \cite[proof of Proposition 3.1]{CYstable}
written out. This keeps track of the number of copies obtained in
order $d$ and avoids using equation (11) of \cite{CYinf}.

\begin{lemma}\label{lem:comparison}
Put $M_d=2^{d-1}-1$. Let $A_d$ be a constant in
\cite[Theorem 1.1]{CY} bounding partition rank by $A_d$ times analytic
rank over finite fields. Over any perfect field $F$ we have
\begin{equation}\label{eq:import}
 \GR(T)\le\bPR(T)\le \PR_F(T)\le C_d\GR(T),
 \qquad C_d=(d-1)\max\{M_d^2,A_d\}.
\end{equation}
Here $\bPR$ is the least $k$ for which $T$ over $\overline F$ lies
in the Zariski closure of the tensors of partition rank at most $k$.
\end{lemma}
\begin{proof}
The first two inequalities work over any field. For the first, the
locus $\GR(T)\le k$ is closed. Indeed, let $N$ be the total dimension
of the first $d-1$ inputs. For $k<N$ the condition is that the common
zeros of the contractions in $\mathbf P^{N-1}$ have dimension at least
$N-k-1$, taking the empty set to have dimension $-1$. The incidence
variety is closed and its projection to tensor space is projective,
so this condition is closed by upper semicontinuity of fibre dimension.
For $k\ge N$ it is automatic. Now use $\GR\le\PR$ over $\overline F$
and take closures. The second inequality follows by extending a
decomposition.

Over a finite field use \cite[Theorem 1.1]{CY} and
\cite[Theorem 2.5(2)]{BL}. Both use analytic rank equal to the negative
base-$|F|$ logarithm of the probability that contraction in the last
slot is zero, by character orthogonality. The second theorem bounds
this rank by $(d-1)\GR(T)$. To use an equal-dimension formulation,
pad each axis with zeros. Projection back and inclusion preserve
partition rank, and the extra free coordinates change neither
codimension nor this probability.

Now let $F$ be infinite and perfect. For a multilinear form $f$ write
$c_F(f)$ for the codimension of the Zariski closure over $\overline F$ of the $F$-rational
tuples annihilating its last slot. We use
\[
 c_F(f)\le\PR_F(f)\le M_d c_F(f).
\]
The upper bound is \cite[Theorem A.1(i)]{KLP}, with slots relabelled.
For the lower bound, from each product term take the factor omitting the
last slot. Assign it to the largest index $j$ it uses. Given the
previous inputs, the $s_j$ equations assigned to $j$ are homogeneous
linear equations in the $j$th input. The dimension of the closure of
rational solutions increases by at least $n_j-s_j$ on adjoining this
input. Indeed, on a largest irreducible component of the previous
closure take a nonempty open chart of maximal matrix rank $h$ on that
component. Rational solutions are dense on each component, since the union
of their closures on the finitely many components is the whole closure.
Solving
with a fixed nonzero $h$-minor identifies the kernels with a product
with affine space of dimension $n_j-h$. Its rational points in the
free coordinates are dense since $F$ is infinite. This also covers
$h=0$. Summing gives the lower bound. For a direct sum of $k$ copies
the annihilating set is a Cartesian product, so
$c_F(f^{\oplus k})=k c_F(f)$. In particular
\[
 k\PR_F(f)/M_d\le \PR_F(f^{\oplus k}).
\]

Take $f=T$ and $r_*=\PR_{\overline F}(f)\le M_d\GR(f)$ by the same
upper bound over $\overline F$. The finitely many coefficients of
a minimizing decomposition lie in a finite extension $L/F$ of degree
$m$. Since $F$ is perfect we may write $L=F(\theta)$. Fix any
nonzero $F$-linear functional $\lambda:L\to F$. Regard $H=\lambda\circ f_L$
as a form over $F$ on the underlying $F$-spaces of the extended inputs.
Then $\PR_F(H)\le mr_*$. Indeed, in an $F$-basis $(e_h)$ of $L$ write
one factor of a product as $A=\sum_h e_h A_h$. Then
$\lambda(AB)=\sum_h A_h\lambda(e_h B)$ uses at most $m$ products
on the same partition.

Set $k=\lfloor(m-1)/(d-1)\rfloor+1=\lceil m/(d-1)\rceil$.
Take distinct $b_1,\ldots,b_k\in F$ and polynomials $P_j$ of degree
less than $k$ with $P_j(b_l)=\delta_{jl}$. Evaluating the unique
polynomial representative of degree less than $m$ of an element of
$F(\theta)$ at $b_j$
defines an $F$-linear functional. It has the form $u\mapsto\lambda(c_j u)$
for some $c_j\in L$, since $c\mapsto\lambda(c\,\cdot)$ is injective
because every nonzero multiplier is invertible and both spaces have dimension $m$.
In $H$ substitute
\[
 x_i=\sum_{j=1}^k P_j(\theta)x_{ij}\quad(i<d),
 \qquad x_d=\sum_{j=1}^k c_j x_{dj},
\]
where each $x_{ij}$ belongs to the original $i$th input space.
In the summand indexed by $j$ in the last slot, the first $d-1$ slots
produce a polynomial in $\theta$ of degree at most $(d-1)(k-1)<m$.
Thus $\lambda(c_j\,\cdot)$ evaluates that polynomial at $b_j$.
The result is $\sum_j f(x_{1j},\ldots,x_{dj})=f^{\oplus k}$.
These substitutions are linear in each grouped input, so
\[
 \frac{k}{M_d}\PR_F(f)\le \PR_F(f^{\oplus k})
 \le \PR_F(H)\le mr_*\le mM_d\GR(f).
\]
Since $m/k\le d-1$, this proves \eqref{eq:import}.
\end{proof}

\begin{proof}[Proof of Theorem~\ref{th:part}]
Put $D=d-1$ and $g_0=\GR(T)$. Lemma~\ref{lem:comparison} gives
$g_0\ge\ell/C_d$. Taking every budget equal to $\ell$ in
\eqref{eq:budgets} gives
\[
 \frac{\ell}{\GR(U)}< K_d:=D^d C_d+\sum_{j=1}^d D^j .
\]
Geometric rank is unchanged by field extension since the dimensions of
the defining algebraic sets are unchanged under extension of algebraically
closed fields. Thus $\PR_L(U_L)\ge\GR(U)>\ell/K_d$ simultaneously
for all extensions $L/F$.
\end{proof}

The same reasoning gives a border partition rank statement over any
field. Apply \eqref{eq:import} over $\overline F$, starting with
$\bPR(T)\ge\ell$. Then $\PR_{\overline F}(T)\ge\ell$, so the same
choice yields $\bPR(U)\ge\GR(U)>\ell/K_d$. An ordinary partition
rank lower bound over an imperfect field need not supply the starting
geometric bound by the argument here.

\subsection*{Three axes and the field restriction}
For $d=3$, the geometric argument can use the comparisons of Cohen and
Moshkovitz \cite[proof of Theorem 3.1 and Proposition 3.2]{CM} over
algebraically closed and perfect fields. The direct slice-rank argument
gives stronger retention over every field. For $d\ge4$, whether linear
sides suffice to retain a fixed fraction of ordinary partition rank
over an arbitrary field remains open here.

\section*{Acknowledgments}
I am grateful to Ajarn Thotsaporn Thanatipanonda for his support and
discussions of the earlier three-tensor work.
OpenAI Codex assisted with deriving the factorial weights and bounds in
the selection argument. It proposed and developed the support-based
deletion proof and its random-restriction consequence, checked examples
by computer, compared references and assisted with writing.
It also proposed and internally checked the quadratic flag-descent argument
and the exact calculation on Barez's inseparable tensor. It developed
the higher-power estimate and fixed-size sampling argument. It also
assisted with checking the proofs and writing out the infinite-field
comparison in Section~\ref{sec:pr}.
The author assumes full responsibility for the content and correctness of this paper.

\end{document}